\documentclass[a4paper, 11pt, leqno]{article}
\usepackage{amssymb, amsmath, a4wide, enumerate, theorem}
\usepackage{apalike}
\usepackage{comment}
\usepackage{setspace}
\usepackage[all]{xy}
\usepackage{pifont}

\usepackage{lingmacros}

\theorembodyfont{\rmfamily}

\newtheorem{Def}{Definition}

\newtheorem{Prop}{Proposition}

\begin{document}

\author{\O ystein Linnebo \\ University of Oslo} 
\title{Generalized covers as plural relations}
\date{5 December 2026} %

\maketitle

\begin{spacing}{1.5}

\section{Introduction} 

It has been known for some time that covers  can be used to represent articulated plural reference.\footnote{See \cite{Gillon1987}, \cite{Gillon1990}, and \cite{Schwarzschild1996}.} 
In recent work, David Nicolas and Jonathan Payton develop a theory of generalized covers, capable of representing yet more complex forms of articulated plural reference.\footnote{See \cite{Nicolas2025-NICCNA}, \cite{NicolasForthcoming-NICSAA-3}, \cite{Payton2025-PAYFST-2}} 

In their work, we find three different implementations of the theory of generalized covers. I will here focus on a particularly simple implementation that uses dyadic plural relations.\footnote{This implementation is used in \cite{Payton2025-PAYFST-2}; cf. also \cite[fn.~17]{NicolasForthcoming-NICSAA-3}} 
Consider an example of superplural articulation: 
\begin{enumerate}[(1)]
    \item My children, your children, and her children played against each other. 
\end{enumerate}
Suppose my children are $aa$, yours are $bb$, and hers are $cc$. Let $xx$ be all these children. Then the relevant articulation of $xx$ is represented by the relation $R$ that relates $xx$ to $aa$, to $bb$, and to $cc$, but  that relates nothing else. 

The purpose of this note is to shed some light on which higher-level pluralities can and cannot be represented by means of generalized covers, understood as such dyadic plural relations.

\section{Missing higher-level pluralities}

It is easy to see that dyadic relations can represent all superpluralities. Let $xx$ be the underlying plurality, that is, all the individuals involved in this  superplurality. Then---just as in the example of the children---consider the relation $R$ that relates $xx$ to each (plural or individual) member of the superplurality but that relates nothing else. 

What about third-level pluralities or beyond? To examine this, let's do some cardinal arithmetic. 
How many dyadic plural relations are there on a domain of cardinality $\kappa$? Assume, for simplicity, that $\kappa$ is an infinite cardinality.\footnote{I set aside the case where the domain is a proper class. Such domains can be represented using plural logic, and essentially the same argument will go through. If, on the other hand, $\kappa$ is finite, there are $2^\kappa-1$ many pluralities and thus $2^{(2^\kappa-1)\cdot (2^\kappa-1)}$ many dyadic plural relations. We reach the same conclusion as in the main text, namely, that there are more level-three pluralities than dyadic plural relations, provided that $\kappa \geq 3$.} There are $2^\kappa$ many pluralities. So, there are $2^{2^\kappa}$ many ways to choose pluralities to include or not in the extension of a plural property. 
Likewise, there are $2^\kappa \cdot 2^\kappa = 2^\kappa$ many ways to choose first one plurality and then another. So, there are $2^{2^\kappa}$ many choices of such pairs of pluralities when specifying the extension of a dyadic plural relation. 

This means that there are no more such relations than there are superpluralities. It follows that we cannot in this way represent all third-level pluralities (i.e., pluralities of superpluralities) or above.

This observation raises some questions. What are the missing third-level pluralities? More generally, which pluralities of third or higher level can or cannot be represented by means of Nicolas's and Payton's generalized covers?

\section{An illustrative example}

To fix our intuitions, it is helpful to begin with a concrete example of a third-level plurality that cannot be represented by means of dyadic plural relations. 
Suppose the tennis double finals in the past two years were: 
\begin{equation*}
  [[a,b], [c,d]],[[a,c], [b,d]]
\end{equation*}
That is, the same four players participated in the past two finals, but they played in different pairs in the two years: first $a$ and $b$ against $c$ and $d$, then, $a$ and $c$ against $b$ and $d$. 

For ease of reference, let $xx$ be the underlying plurality of all four players. These objects occur three times, with three different articulations: 
\begin{enumerate}[(i)]
    \item as the players involved in the two finals, articulated into the players involved in each final; 
    \item as the players involved in the first final, articulated into $[a,b]$ and $[c,d]$; 
    \item as the players involved in the second final, articulated into $[a,c]$ and $[b,d]$. 
\end{enumerate}
Clearly, no single dyadic relation $R$ can represent all these different articulations. For instance, (ii) requires that $xx$ be related to $[a,b]$ but not $[a,c]$, whereas (iii) requires the opposite. 

The example suggests a general hypothesis. This kind of problem will occur, it appears,  whenever a higher-level plurality involves two (or more) higher-level pluralities, say, $\textbf{x}_1$ and $\textbf{x}_2$, that articulate one and the same underlying plurality in different ways. Then, any dyadic relation~$R$ will run together the articulation of these higher-level pluralities.

\section{A general analysis} 

Let us undertake a more systematic investigation of which higher-level pluralities can and cannot be represented by means of dyadic plural relations. This investigation will confirm (a version of) the hypothesis just articulated. 

I begin by identifying a simple class of dyadic plural relations that can be used to represent higher-level pluralities. (Later I show how to define a larger class, at the cost of some added complexity.) 
\begin{Def}\label{def:simply-rep}
    We say that a dyadic plural relation $R$ is \textit{simply representing} iff: 
\begin{enumerate}[(a)]
  \item $R$ is converse well-founded; 
  \item if $R(xx,yy)$, then $yy$ are a proper subplurality of $xx$. 
\end{enumerate}    
\end{Def}

Next, I define the rank of a plurality $xx$ relative to a simply representing $R$, written $rk_R(xx)$. First, suppose $R$ does not relate $xx$ to anything. Then, if $xx$ are a singleton plurality, we let $rk_R(xx)$ be 0; but if $xx$ are two or more, we let the rank be 1.\footnote{This ensures that rank 0 vs. 1 marks the distinction individual vs. proper plurality. There would be no mathematical obstacle to assigning both individuals and pluralities the same rank.} Second, suppose $R$ does relate $xx$ to other pluralities. Then we let the $R$-rank of $xx$ be sup$\{rk_R (yy)+1: R(xx,yy)\}$. 


\begin{Prop}  
Suppose $R$ is simply representing. Then 
$xx$ and $R$ represent a unique higher-level plurality. 
\end{Prop}
\emph{Proof}. 
We proceed by induction on the $R$-rank of $xx$. Suppose the $R$-rank of $xx$ is 0. Then $xx$ consist of a single object, which bears $R$ to nothing. So we let $xx$ and $R$ represent this single object. Likewise, when $xx$ are more than one in number and $R$ does not relate $xx$ to anything, we let $xx$ and $R$ represent this plurality. For the induction step, suppose every plurality of $R$-rank $< \alpha$ represents a unique higher-level plurality. Then we let a plurality $xx$ of $R$-rank $\alpha$ represent the higher-level plurality whose members are precisely the higher-level pluralities represented by each $yy$ such that $R(xx,yy)$. $\dashv$

\begin{Prop}  
This scheme for representing higher-level pluralities 
works for any higher-level plurality that does not involve two distinct higher-level pluralities that are based on the very same underlying plurality. 
\end{Prop}
\emph{Proof}. 
We proceed by induction on $R$-rank. Trivially, every individual and plurality can be represented in this way. For the induction step, suppose the claim holds for $R$-rank $<\alpha$. Consider a higher-level plurality $\textbf{x}$ of $R$-rank $\alpha$ that satisfies the assumption. Then, for each of \textbf{x}'s members, there are $yy_\gamma$ and $R_\gamma$ that represent this member. \emph{Now, by the assumption, the fields of $R_\gamma$ are disjoint.} Thus, \textbf{x} is represented by means of $xx$, defined as the underlying plurality of all individuals on which $\textbf{x}$ is based, and the relation $R$, defined as the result of unioning the $R_\gamma$ and adding that $xx$ bears $R$ to each of the mentioned $yy_\gamma$. $\dashv$

\vspace{4mm}\noindent 
Note that the restriction in the statement of the proposition is invoked in the key step marked in italics.

At the price of a slightly more complex representation, we can---as David Nicolas has pointed out---improve the results somewhat. We begin by revising the definitions made above. 
\begin{Def}\label{def:rep}
    We say that a dyadic plural relation $R$ is \textit{representing} iff: 
\begin{enumerate}[(a)]
  \item $R$ is converse well-founded once self-pairs $R(xx,xx)$ are set aside; 
  \item if $R(xx,yy)$, then $yy$ are among $xx$ (but not necessarily properly so); 
  \item if $R(xx, xx)$, then there is also a proper subplurality $yy$ of $xx$ such that $R(xx,yy)$.  
\end{enumerate}    
\end{Def}
The idea is to allow $xx$ to be articulated into $xx$ themselves as well as a (possibly further articulated) proper subplurality. For example, the superplurality $[[a,b],a]$ is represented by the relation that relates $[a,b]$ to themselves and also to $a$, but that relates nothing else. 

Next, we revise the definition of rank assignment by using the following clause: 
\begin{equation}
    rk_R(xx) = \textrm{sup}\{rk_R (yy)+1: R(xx,yy) \wedge yy \neq xx\} \notag
\end{equation}
as well as the added stipulation that, if $R(xx,xx)$, then $rk_R(xx)$ cannot be less than 2. 

\begin{Prop}  
This scheme for representing higher-level pluralities 
works for any higher-level plurality that does not involve two or more distinct higher-level pluralities that are based on the very same underlying plurality, unless these higher-level pluralities 
\begin{enumerate}[(i)]
    \item consist of $xx$ articulated into themselves, as a member of level 1, and a (possibly further articulated) proper subplurality; or
    \item have the same articulation in all occurrences.  
\end{enumerate} 
\end{Prop}
\emph{Proof sketch}. We modify the proof of Proposition 2 as follows. Given a case of $R(yy,yy)$, we let $yy$ represent the higher-level plurality articulated into $yy$ themselves (as a level-1 plurality) alongside all the other generalized pluralities that are represented by some $zz$ such that $R(yy,zz)$.  Furthermore, we observe that our representational scheme doesn't actually require that the relations $R_\gamma$ from the earlier proof have disjoint fields. The scheme works also when the mentioned relations are consistent, in the sense that they  relate any plurality they share to the same things.
Intuitively, this ensures that all of the higher-level pluralities in question are articulated in the very same way. $\dashv$

\vspace{4mm}
It is hard to see how one can get further than Proposition 3 with dyadic plural relations. But in work in progress, ``How much of higher-level plural talk can be analysed away?'', Nicolas develops a yet more general notion of ``tree covers'' that overcomes the restrictions identified in this note.\footnote{I am grateful to David Nicolas and Jonathan Payton for discussion and comments on an earlier version of this note.} 


 \bibliographystyle{apalike}
\bibliography{Total}

@Preamble{ " \newcommand{\noop}[1]{} " }

@ARTICLE{Gillon1990,
  author = {Brendan Gillon},
  title = {Plural Noun Phrases and Their Readings: A Reply to {L}asersohn},
  journal = {Linguistics and Philosophy},
  year = {1990},
  volume = {13},
  pages = {477-485}
}

@ARTICLE{Gillon1987,
  author = {Brendan Gillon},
  title = {The Readings of Plural Noun Phrases in English},
  journal = {Linguistics and Philosophy},
  year = {1987},
  volume = {10},
  pages = {199-219}
}

@BOOK{Schwarzschild1996,
  title = {Pluralities},
  publisher = {Kluwer Academic Publishers},
  year = {1996},
  author = {Roger Schwarzschild}
}

@article{Nicolas2025-NICCNA,
	author = {David Nicolas and Jonathan D. Payton},
	doi = {10.1007/s11229-024-04825-3},
	journal = {Synthese},
	number = {4},
	pages = {1--29},
	publisher = {Springer Verlag},
	title = {Collective Nouns and the Distribution Problem},
	volume = {205},
	year = {2025}
}

@article{NicolasForthcoming-NICSAA-3,
	author = {David Nicolas and Jonathan D. Payton},
	doi = {10.1080/0020174x.2024.2440765},
	journal = {Inquiry: An Interdisciplinary Journal of Philosophy},
	title = {Superplurals Analyzed Away},
	year = {2025}
}

@article{Payton2025-PAYFST-2,
	author = {Jonathan D. Payton},
	doi = {10.1111/phpr.13136},
	journal = {Philosophy and Phenomenological Research},
	number = {3},
	pages = {983--1012},
	title = {From Singular to Plural...And Beyond?},
	volume = {110},
	year = {2025}
}

\end{spacing}
\end{document}